\documentclass[11pt,a4paper]{article}
\usepackage[T1]{fontenc}
\usepackage{lmodern}
\usepackage{amsmath,amssymb,amsthm,mathtools}
\usepackage[a4paper,margin=28mm]{geometry}
\usepackage{microtype}
\usepackage[hidelinks]{hyperref}
\usepackage{enumitem}
\setlist{itemsep=4pt,topsep=5pt}
\newtheorem{theorem}{Theorem}[section]
\newtheorem{lemma}[theorem]{Lemma}

\newtheorem{claim}[theorem]{Claim}
\newcommand{\R}{\mathbb R}
\newcommand{\cl}{\operatorname{cl}}

\newcommand{\cR}{\mathcal R}

\DeclareMathOperator{\spn}{span}
\newcommand{\Md}{\mathcal M_d}
\newcommand{\Mu}{\mathcal M_{d+1}}

\title{\bf Connectivity-critical edges in rigidity matroids}

\author{Tibor Jord\'an\thanks{Department of Operations Research, ELTE E\"otv\"os Lor\'and University, and the HUN-REN-ELTE Egerv\'ary Research Group
on Combinatorial Optimization, P\'azm\'any P\'eter s\'et\'any 1/C, 1117 Budapest, Hungary.
e-mail: {\tt tibor.jordan@ttk.elte.hu}.}}

\date{December 11, 2026}

\hypersetup{pdftitle={\bf Connectivity-critical edges in rigidity matroids}}
\begin{document}
\maketitle
\vspace{-1.5em}

\begin{abstract}
Let $\cR_d(G)$ denote the $d$-dimensional generic rigidity matroid of a graph $G$. Suppose that $G$ has at least two edges. 
We prove that (i) if $\cR_{d+1}(G)$ is connected, then $\cR_d(G-e)$
is connected for all $e\in E(G)$, and (ii) if $\cR_{d}(G)$ is connected and
$\cR_d(G-e)$ is disconnected for some $e\in E(G)$, 
then $e$ is a bridge of $\cR_{d+1}(G)$.
These results resolve two conjectures of Garamv\"olgyi and Jord\'an (Europ. J. Combin. 108, 2023).
Both conclusions are extended to representable abstract rigidity matroids that satisfy a coning property.
We also show that, for $d\geq 2$, every $\cR_d$-independent graph $H$ has an  $\cR_d$-connected supergraph whose connectivity-critical edges are precisely the edges of $H$.
\end{abstract}

\section{Introduction}

Rigidity matroids and their connectivity properties play an important role in the theory of rigid and globally rigid graphs and frameworks, see, e.g., \cite{GJ,GJJ,GSS}. In this context it is useful to explore structural properties of the set of connectivity-critical edges of a graph.
In this paper we prove the following results, which resolve Conjectures 4.11 and 4.12 of
 Garamv\"olgyi and Jord\'an \cite{GJ}.  
Basic definitions and notation concerning the $d$-dimensional
 generic rigidity matroid $\cR_d(G)$ of a graph $G$ are given in the next section, see also  \cite{GJ,GJJ,GSS,Whlong}.

\begin{theorem}\label{thm:main}
Let $G=(V,E)$ be a graph with 
$|E|\geq 2$ and let $d\geq 1$ be an integer.
If $\cR_{d+1}(G)$ is connected,
then $\cR_d(G-e)$ is connected for every
$e\in E$.
\end{theorem}

The second result is 
a local version of \cite[Theorem 5.2(a)]{GJJ}.

\begin{theorem} 
\label{thm:bridge}
Let $G=(V,E)$ be a graph with 
$|E|\geq 2$ and let $d\geq 1$ be an integer.
If $\cR_d(G)$ is connected and 
$\cR_d(G-e)$ is disconnected for some $e\in E$, 
then $e$ is a bridge of
$\cR_{d+1}(G)$.
\end{theorem}

The equivalence of the statements given in Theorems \ref{thm:main} and \ref{thm:bridge}
was shown in \cite[Theorem 4.13]{GJ}. The special cases $d=1,2$ of the conjectures were also verified in \cite{GJ}.


In Section \ref{sec:ext} we shall extend Theorems \ref{thm:main} and \ref{thm:bridge} to
representable abstract rigidity matroids that satisfy a coning property.
Although some proofs become shorter in the abstract setting, we first give the more geometric arguments in Section \ref{sec:local}, since the methods used may be of independent interest.
In Section \ref{sec:embed}
we show that, for $d\geq 2$, every $\cR_d$-independent graph $H$ has an  $\cR_d$-connected supergraph whose connectivity-critical edges are precisely the edges of $H$.

\section{Preliminaries}\label{sec:prelim}

A $d$-dimensional {\it framework} is a pair $(G,p)$, where $G=(V,E)$ is a simple graph and $p:V\to \R^d$
is a map. Each edge $uv\in E$ corresponds to a line segment in $(G,p)$ that connects
the points $p(u)$ and $p(v)$. The {\it rigidity matrix} $R(G,p)$ of the framework
$(G,p)$ is an $|E|\times d|V|$ matrix, in which the row of an edge $uv$ contains
$p(u)-p(v)$ (resp. $p(v)-p(u)$) in the $d$-tuple corresponding to $u$ (resp. $v$), and each
remaining entry in this row is zero.
We say that an assignment $\omega:E\to \mathbb{R}$ is 
an \emph{equilibrium stress} of $(G,p)$ if for all $x\in V$
we have
\begin{equation}\label{eq:equilibrium}
 \sum_{y:xy\in E}\omega_{xy}(p(x)-p(y))=0.
\end{equation}
Equivalently, $\omega$ is the coefficient vector of a linear dependence among the rows of $R(G,p)$.

A \emph{trivial infinitesimal motion} $m:V\to {\mathbb R}^d$ of $(G,p)$ can be written as
\[
 m(x)=Ap(x)+t
\]
for all $x\in V$,
where $A$ is a skew-symmetric $d\times d$ matrix and $t\in\R^d$.
Every such motion belongs to the kernel of the rigidity matrix. Thus
every vector in the row space of $R(G,p)$ is orthogonal to every
trivial infinitesimal motion of $(G,p)$. 

The $d$-dimensional generic rigidity matroid $\cR_d(G)$ of a graph $G$ is the row matroid of $R(G,p)$, for a generic $p$ in ${\mathbb R}^d$. The rank function
of $\cR_d(G)$ will be denoted by $r_d$.
We shall use
the following results.

\begin{theorem} (\cite[Theorem 5.1]{GGJ})
\label{thm:ordinary}
If $\cR_{d+1}(G)$ is connected, then $\cR_d(G)$ is connected.
\end{theorem}

A non-adjacent pair $\{u,v\}$ of vertices of a graph $G$ is said to be {\it $d$-linked} in $G$
if $r_d(G+uv)=r_d(G)$, or equivalently, if $e=uv$ is not a bridge in $\cR_d(G+e)$.
The pair is
{\it vertex-redundantly $d$-linked} in $G$ if 
$\{u,v\}$ is $d$-linked in $G-z$ for all $z\in V\setminus \{u,v\}$.

\begin{lemma} (\cite[Lemma 3.5]{GJJ})
\label{lem:drop}
Let $\{u,v\}$ be
$(d+1)$-linked in $G$. Then $\{u,v\}$ is
vertex-redundantly $d$-linked in $G$.
\end{lemma}

\section{Solutions of the conjectures}
\label{sec:local}

Our proof will rely on 
the following lemma, which shows that if an edge weighting satisfies the equilibrium condition (\ref{eq:equilibrium})
at all vertices of a framework $(H,p)$, except possibly $u$ and $v$, then it can be extended to an equilibrium stress of $(H+uv,p)$.

\begin{lemma}
\label{lem:key}
Let $H=(V,E)$ be a graph with $|V|\ge 3$, let $u,v\in V$ with
$e=uv\notin E$, and let $(H,p)$ be a $d$-dimensional framework
satisfying
$p(u)\ne p(v)$. Suppose that $\omega:E\to \R$ satisfies
(\ref{eq:equilibrium})
for all $x\in V-\{u,v\}$.
Then there is a scalar $\lambda$ for which
\begin{equation}
\label{lambda}
\lambda(p(u)-p(v)) = \sum_{y:uy\in E}\omega_{uy}(p(u)-p(y))= - \sum_{y':vy'\in E}\omega_{vy'}(p(v)-p(y')).
\end{equation}
\end{lemma}

\begin{proof}
Let us define 
\begin{equation}
 f(x)=\sum_{y:xy\in E}\omega_{xy}(p(x)-p(y))
\end{equation}
for all $x\in V$. Then the vector $f=(f(x))_{x\in V}$ is the linear combination of the
rows of $R(H,p)$ with coefficients $\omega$. Hence $f$ is orthogonal to every
trivial infinitesimal motion
$m(x)=Ap(x)+t$ of $(H,p)$, where $A$ is 
skew-symmetric and $t\in \R^d$. Thus
\[
 \sum_{x\in V}f(x)^{\mathsf T}(Ap(x)+t)=0.
\]
By the assumption of the lemma, only the $d$-tuples of $u,v$ can be non-zero in $f$,  which gives
\begin{equation}\label{eq:twovertices}
 f(u)^{\mathsf T}(Ap(u)+t)+f(v)^{\mathsf T}(Ap(v)+t)=0.
\end{equation}
Taking $A=0$ and $t=f(u)+f(v)$ in (\ref{eq:twovertices}) gives
%
$\|f(u)+f(v)\|^2=0$, and therefore $f(v)=-f(u)$.
Substituting this into~\eqref{eq:twovertices} and putting $q=p(u)-p(v)$, we obtain
\begin{align*}
 0&=f(u)^{\mathsf T}(Ap(u)+t)-f(u)^{\mathsf T}(Ap(v)+t)\\
  &=f(u)^{\mathsf T}A(p(u)-p(v))=f(u)^{\mathsf T}Aq.
\end{align*}

We next verify that $\{Aq:A^{\mathsf T}=-A\}=q^\perp$.
The inclusion in $q^\perp$ follows from skew-symmetry, since $q^{\mathsf T}Aq=0$.
Conversely, for $r\in q^\perp$, define
\[
 A=\frac{rq^{\mathsf T}-qr^{\mathsf T}}{q^{\mathsf T}q}.
\]
The denominator is positive because $q\ne0$. Moreover, we obtain
\begin{align*}
 A^{\mathsf T}
 &=\frac{(rq^{\mathsf T})^{\mathsf T}-(qr^{\mathsf T})^{\mathsf T}}
         {q^{\mathsf T}q}
 =\frac{qr^{\mathsf T}-rq^{\mathsf T}}{q^{\mathsf T}q}=-A,
 \end{align*}
 and $r^{\mathsf T}q=0$ gives
\begin{align*}
 Aq&=\frac{r(q^{\mathsf T}q)-q(r^{\mathsf T}q)}{q^{\mathsf T}q}
    =\frac{r(q^{\mathsf T}q)}{q^{\mathsf T}q}=r.
\end{align*}

It follows that $f(u)^{\mathsf T}r=0$ for every $r\in q^\perp$.
This implies that $f(u)=\lambda q$ and
$f(v)=-\lambda q$ for some scalar $\lambda$.
\end{proof}

The next lemma establishes a new link between vertex-redundant linkedness and the connected components of the rigidity matroid.

\begin{lemma}
\label{lem:local}
Let $H=(V,E)$ be a graph with $|V|\geq 3$ and let $u,v\in V$
with $uv\notin E$. Suppose that $\{u,v\}$ is
vertex-redundantly $d$-linked in $H$. Then there is a unique
component $H'$ of $\cR_d(H)$ for which $\{u,v\}$ is
vertex-redundantly $d$-linked in $H'$.
\end{lemma}

\begin{proof}
Let $p:V\to \R^d$ be a generic map, fixed in the rest of the proof.
Let
$E_1,\ldots,E_t$ be the (edge sets of the) connected components of $\cR_d(H)$
and let $e=uv$. Since $\{u,v\}$ is (vertex-redundantly) $d$-linked in $H$, there exists a circuit 
$C\subseteq E\cup\{e\}$ of $\cR_d(H+e)$ 
containing $e$.
The dependence of $C$ gives rise to an equilibrium
stress $\omega$ of the framework $(H+e,p)$, whose support is $C$. By normalizing the stress, if necessary, we may assume that
$\omega_e=1$. 

For each component $E_i$, let $f_i=(f_i(x))_{x\in V}$ be the
linear combination of the rows of $R(H,p)$ corresponding to $E_i$ with coefficients
$\omega|_{E_i}$. The $d$-tuple corresponding to $x\in V$ in $f_i$ is
\begin{equation}\label{eq:componentblocks}
 f_i(x)=\sum_{y:xy\in E_i}\omega_{xy}(p(x)-p(y)).
\end{equation}
We regard the $d$-tuples $f_i(x)$ and positions $p(x)$ as column vectors.

\begin{claim}
\label{c1}
For all $i$, $1\leq i\leq t$, and
$x\notin \{u,v\}$ we have
\begin{equation}\label{eq:support}
 f_i(x)=0.
\end{equation}
\end{claim}

\begin{proof}
Fix $z\notin\{u,v\}$. By the hypothesis of the lemma, there is a circuit $C_z$ in $\cR_d((H-z)+e)$ containing $e$. 
Let $\omega^{(z)}$ be the corresponding equilibrium stress of the framework $((H-z)+e,p)$, normalized so that $\omega^{(z)}_e=1$ holds, and extended by zeros to the remaining edges.
The difference $\eta^{(z)}=\omega-\omega^{(z)}$ is a (possibly zero) equilibrium stress of $(H,p)$.
Since $\eta^{(z)}$ can be written as the sum of equilibrium stresses supported on circuits, 
%
$\eta^{(z)}|_{E_i}$ is an equilibrium stress for every $i$, and its equation at $z$ is
\[
 0=\sum_{y:zy\in E_i}
       \bigl(\omega_{zy}-\omega^{(z)}_{zy}\bigr)(p(z)-p(y))
   =f_i(z)-\sum_{y:zy\in E_i}\omega^{(z)}_{zy}(p(z)-p(y)).
\]
As $C_z$ avoids $z$, 
every coefficient in the last sum is zero, and hence $f_i(z)=0$.
The claim follows.
\end{proof}

Let $q=p(u)-p(v)\ne0$. By Lemma \ref{lem:key}, for every $i$,
$1\leq i\leq t$, there is
a scalar $\lambda_i$ such that
\begin{equation}\label{eq:endblocks}
 f_i(u)=\lambda_i q,\qquad f_i(v)=-\lambda_i q.
\end{equation}

To complete the proof of the lemma let us
choose an index $i$ ($1\leq i\leq t$) for which $D=C\cap E_i$ is nonempty, and let
$\tau=\omega|_D$ and $\lambda=\lambda_i$.
Such an $i$ exists because $p(u)\ne p(v)$ 
implies that $C\ne\{e\}$. Then $\tau$ is nonzero, and it gives rise to a linear combination of
some rows of $R(H,p)$ which 
is exactly $f_i$, as defined in (\ref{eq:componentblocks}).
If $\lambda=0$, then~\eqref{eq:support} and~\eqref{eq:endblocks}
say that $\tau$ is a nonzero equilibrium stress supported on $D$.
But $D\subseteq C\setminus\{e\}$ is independent in $\cR_d(H)$, a contradiction.
Hence $\lambda\ne0$.
Let us extend $\tau$ to
$D\cup\{e\}$ by retaining $\tau$ on $D$ and
assigning $-\lambda$ to $e$.
Equations~\eqref{eq:support} and~\eqref{eq:endblocks} show 
that the resulting linear combination of the rows of $R(H+e,p)$ is zero.
This gives a nonzero equilibrium stress of $(H+e,p)$, supported
on $D\cup \{e\}$, so $D\cup\{e\}$ is dependent.
As it is a subset of the circuit $C$, minimality implies
\[
 C=D\cup\{e\}\subseteq E_i\cup\{e\}.
\]
Since $C$ was arbitrary, the restriction of every circuit through $e$ in $H+e$ to $E$ is contained in
one component of $\cR_d(H)$.

Suppose that two circuits $C_1,C_2$ through $e$ in $H+e$ lie in
$E_i\cup\{e\}$ and $E_j\cup\{e\}$ with $i\ne j$.
By the circuit elimination axiom this implies that
there is a circuit
\[
 C'\subseteq(C_1\cup C_2)\setminus\{e\}.
\]
It cannot be contained in $C_1\setminus\{e\}$ or
$C_2\setminus\{e\}$, since both are independent.
Therefore it meets both $E_i$ and $E_j$, a contradiction.
Hence there is one common component $E_j$ for all circuits
through $e$ in $H+e$. 
For each $z\in V\setminus \{u,v\}$, choose a circuit $C_z$ of $\cR_d((H-z)+e)$ containing $e$.
By the preceding argument, $C_z\setminus \{e\}\subseteq E_j\cap E(H-z)$.
Hence $e\in \cl_d(E_j\cap E(H-z))$, as required.
\end{proof}

We are ready to prove our main result.

\begin{proof}[Proof of Theorem~\ref{thm:main}]
Let us fix $e=uv\in E(G)$ and put $H=G-e$.
Since $\cR_{d+1}(G)$ is connected and has at least two elements,
$e$ is not a bridge. Thus $\{u,v\}$ is $(d+1)$-linked in $H$.
By Lemmas ~\ref{lem:drop} and \ref{lem:local} we obtain that
$\{u,v\}$ is
vertex-redundantly $d$-linked in a unique component $E_j$ of
$\cR_d(H)$. In particular, 
$uv\in\cl_d(E_j)$. 
Thus the addition of $e$ to $H$ cannot change the connected components
of $\cR_d(H)$
which are
different from $E_j$.
Since $\cR_d(G)$ is connected by
Theorem~\ref{thm:ordinary}, this implies that $\cR_d(H)$ has only one
component.
\end{proof}

Theorem \ref{thm:bridge} now follows from \cite[Theorem 4.13]{GJ}.
We remark that the proof idea of Claim \ref{c1} is similar to that of \cite[Theorem 3.3]{GJJ}.


\section{Extensions to representable abstract rigidity matroids}
\label{sec:ext}

The {\it cone} $H*z$ of a graph $H$ is obtained from $H$ by adding a new vertex $z$ and edges from $z$ to each vertex of $H$.
In this section we consider families ${\cal M}_d(K_n)$ of representable $d$-dimensional abstract rigidity matroids, for $d\geq 1$, defined on the edge sets of complete graphs, 
compatible with restrictions to smaller vertex sets and
satisfying the following coning property:
a graph 
\begin{equation}
\label{cone}
H\ \hbox{is}\
{\cal M}_d\hbox{-independent if and only if}\ H*z\ \hbox{is}\ {\cal M}_{d+1}\hbox{-independent}.
\end{equation}
For a graph $H$ on $n$ vertices 
${\cal M}_d(H)$ denotes the restriction of ${\cal M}_d(K_n)$ to the
edge set of $H$.
For example, the families of the $d$-dimensional rigidity, hyperconnectivity, and cofactor matroids 
satisfy all of these conditions, including the coning property, see \cite{Kalai, Whlong}.
We shall first prove the abstract rigidity matroid version of Theorem \ref{thm:bridge}.
Then we extend
Theorem \ref{thm:ordinary}
to representable matroids and use this extension to generalize Theorem \ref{thm:main} in a similar manner.

For integers $n\geq 0$, $d \geq 1$, let
$S(n,d)=dn-{\binom{d+1}{2}}$ (resp. $S(n,d)={\binom{n}{2}}$), when
$n\geq d$ (resp. $n\leq d-1$).
The following properties of $d$-dimensional abstract rigidity matroids are known
\cite{GSS}: the rank of ${\cal M}_d(K_n)$ is equal to $S(n,d)$,
adding a vertex with at most $d$ incident edges preserves ${\cal M}_d$-independence, and the union of ${\cal M}_d$-rigid graphs sharing at least $d$ vertices is ${\cal M}_d$-rigid (where a graph $H$ on $n$ vertices is said to be {\it ${\cal M}_d$-rigid} if the rank of ${\cal M}_d(H)$ is equal to the rank of
${\cal M}_d(K_n)$).

The following lemmas may also be useful in other problems of rigidity theory. For a vertex set $A$ let $K(A)$ denote the edge set of the complete graph on $A$.

\begin{lemma}\label{intersection}
Let $(a_f)_{f\in K(V)}$ represent an abstract $d$-rigidity matroid ${\cal M}_d(K_n)$ on vertex set $V$, and put $W(A)=\spn\{a_f:f\in K(A)\}$. Then for all $A,B\subseteq V$ we have
\begin{equation}\label{clique-intersection}
W(A)\cap W(B)=W(A\cap B).
\end{equation}
Furthermore, if $|V|\ge3$ and $e=uv$, then
\begin{equation}\label{edge-line}
\bigcap_{z\in V\setminus\{u,v\}}W(V\setminus\{z\})=\spn\{a_e\}.
\end{equation}
\end{lemma}

\begin{proof} Let $r_d$ denote the rank function of ${\cal M}_d(K_n)$ and
put $t=|A\cap B|$. We claim that
\begin{equation}
\label{r}
r_d(K(A)\cup K(B))=S(|A|,d)+S(|B|,d)-S(t,d).
\end{equation}
For $t\ge d$, this follows from the rigidity gluing property and the
formula for the rank of complete graphs.
For $t<d$ we first observe that the submodularity of the rank function yields $\leq$ in (\ref{r}). To see the other direction, start with a basis of $K(A)$ and add the vertices of $B\setminus A$ in order, joining the $j$th to $\min\{d,t+j-1\}$ earlier vertices of $B$. This preserves independence and adds $S(|B|,d)-S(t,d)$ edges. 
Thus $\geq$ also holds, which gives (\ref{r}).
Then (\ref{clique-intersection}) follows from the dimension formula of subspaces.
Finally, we obtain \eqref{edge-line}  by repeated applications of (\ref{clique-intersection}).
\end{proof}

\begin{lemma}\label{localization}
Let ${\cal M}_d(K_n)$ be a representable abstract $d$-rigidity matroid on vertex set $V$, with $|V|\ge3$ and closure $\cl_d$. Let $H=(V,E)$ and $e=uv\notin E$. If
\[
e\in\cl_d(E(H-z))\qquad\text{for every }z\in V\setminus\{u,v\},
\]
then there is a unique connected component $E_j$ of ${\cal M}_d(H)$ such that
\[
e\in\cl_d(E_j\cap E(H-z))\qquad\text{for every }z\in V\setminus\{u,v\}.
\]
Furthermore, every circuit of ${\cal M}_d(H+e)$ containing $e$ lies in $E_j\cup\{e\}$.
\end{lemma}

\begin{proof}
Fix a representation $(a_f)_{f\in K(V)}$ of ${\cal M}_d(K_n)$. If $E_1,\ldots,E_t$ are the connected components of ${\cal M}_d(H)$, then $\spn \{a_f: f\in E(H)\} = U_1\oplus U_2\oplus ... \oplus U_t$, where
%
$U_i=\spn\{a_f:f\in E_i\}$, $1\leq i\leq t$. 
The direct sum decomposition and the fact that ${\cal M}_d(K_n)$ is representable imply that in the sum
$a_e=\sum_i b_i$, $b_i\in U_i$, the summands $b_i$ are unique. For every $z\notin\{u,v\}$, the hypothesis and uniqueness of this decomposition give
\[
b_i\in\spn\{a_f:f\in E_i\cap E(H-z)\}\subseteq W(V\setminus\{z\}).
\]
By \eqref{edge-line}, each $b_i$ lies in $\spn\{a_e\}$. Since $a_e\ne0$ and the sum of the $U_i$'s is direct, exactly one $b_j$ is nonzero, and $b_j=a_e$. This proves the first statement of the lemma. Adjoining $a_e\in U_j$ preserves the direct-sum decomposition, so every circuit through $e$ lies in $E_j\cup\{e\}$.
\end{proof}

We are ready to prove the first main result of this section.

\begin{theorem}\label{critical}
Suppose that ${\cal M}_d$, $d\geq 1$, is a family of representable abstract $d$-rigidity matroids that satisfies the coning property.
Let $G=(V,E)$ be a graph with $|E|\geq 2$.
If $\Md(G)$ is connected and $\Md(G-e)$ is disconnected for some $e\in E$, then $e$ is a bridge of $\Mu(G)$.
\end{theorem}

\begin{proof}
Put $H=G-e$, where $e=uv$, and suppose that $e$ is not a bridge of $\Mu(G)$. Then $e\in\cl_{d+1}(E(H))$. For every $z\notin\{u,v\}$, we have $H\subseteq(H-z)*z$, so
(\ref{cone}) yields
\[
e\in \cl_d(E(H-z)).
\]
Lemma~\ref{localization} therefore confines every circuit through $e$ to $E_j\cup\{e\}$ for one connected component $E_j$ of $\Md(H)$. Circuits avoiding $e$ lie within connected components of $\Md(H)$. Hence the circuit axiom implies that
adding $e$ cannot connect these connected components, contradicting the connectivity of $\Md(G)$.
\end{proof}

We continue with the general version of the dimension dropping result, Theorem \ref{thm:ordinary}.

\begin{lemma}
\label{descent}
Suppose that ${\cal M}_d$, $d\geq 1$, is a family of representable abstract $d$-rigidity matroids that satisfies the coning property.
Let $G=(V,E)$ be a graph with $|V|\geq 3$.
Then every separation of $\Md(G)$ is a separation of $\Mu(G)$. In particular, if $\Mu(G)$ is connected, then $\Md(G)$ is connected.
\end{lemma}

\begin{proof}
Let $(A,B)$ be a separation of $\Md(G)$. Thus $A,B$ form a partition of $E$ with
$r_d(A)+r_d(B)=r_d(E)$.
Let $n=|V|$.
Fix a representation $(a_e)_{e\in K(V)}$ of $\Mu(K_n)$, and for an edge set $F\subseteq E$ 
write
$L(F)=\spn\{a_e:e\in F\}$. 
We claim that $L(A)\cap L(B)=\{0\}$.
Let us fix $z\in V$ and let $S_z$ denote the set of edges
incident with $z$ in $K_{n}$. Choose bases $I_A$ and $I_B$
of $A\setminus S_z$ and $B\setminus S_z$, respectively, in $\Md$.
Since 
$(A,B)$ is a separation, $I_A\cup I_B$ is $\Md$-independent. By (\ref{cone}), 
\begin{equation}
\label{kov}
S_z\cup I_A\cup I_B\ \hbox{is}\ \Mu\hbox{-independent}.
\end{equation}
Moreover, 
\begin{equation}
\label{kov2}
L(A)\subseteq L(S_z\cup I_A)\ \ \hbox{and}\ \ L(B)\subseteq L(S_z\cup I_B).
\end{equation}
Indeed, if $f\in A\setminus (S_z\cup I_A)$, then $I_A+f$ is
$\Md$-dependent. By (\ref{cone}), $S_z\cup I_A+f$ is
$\Mu$-dependent. Since $S_z\cup I_A$
is $\Mu$-independent, $a_f\in L(S_z\cup I_A)$. The same argument also works for $B$, which implies (\ref{kov2}). By (\ref{kov}), 
the intersection of $L(S_z\cup I_A)$ and $L(S_z\cup I_B)$ is
precisely $L(S_z)$. Consequently
\begin{equation}
\label{kov3}
L(A)\cap L(B) \subseteq L(S_z) \ \hbox{for every}\ z\in V.
\end{equation}
Let us choose distinct vertices $u,v,w\in V$. 
Since the addition of a vertex of degree at most $2\leq d+1$ preserves $\Mu$-independence,
the double star
$S_u\cup S_v$ is $\Mu$-independent: start with $uv$ and add each remaining vertex with its two edges to $u,v$. Hence
$$L(S_u)\cap L(S_v)=\spn \{a_{uv}\}.$$
Also $S_w\cup \{uv\}$ is $\Mu$-independent: start with the triangle $uvw$ and add the remaining vertices as leaves at $w$. 
Thus $a_{uv}\notin L(S_w)$.
Applying (\ref{kov3}) with $z=u,v,w$ gives $L(A)\cap L(B)=\{0\}$,
as claimed.
So $A\cup B$ also separates $\Mu(G)$.
\end{proof}

We can now deduce the abstract rigidity matroid version of Theorem \ref{thm:main}.

\begin{theorem}\label{redundant}
Suppose that ${\cal M}_d$, $d\geq 1$, is a family of representable abstract $d$-rigidity matroids that satisfies the coning property.
Let $G=(V,E)$ be a graph with $|E|\geq 2$.
If $\Mu(G)$ is connected, then $\Md(G-e)$ is connected for every $e\in E$.
\end{theorem}

\begin{proof}
By Lemma~\ref{descent}, $\Md(G)$ is connected. If $\Md(G-e)$ were disconnected, Theorem~\ref{critical} would make $e$ a bridge of $\Mu(G)$, which is impossible in a connected matroid with at least two elements.
\end{proof}

\section{Embedding independent graphs in rigid circuits}\label{sec:embed}

Given an $\cR_d$-connected graph $G=(V,E)$, let $$cr_d(G)=\{ e\in E: \cR_d(G-e) \ \hbox{is disconnected}\}$$
be the set of connectivity-critical edges.
%
Let us call a graph $H$ {\it $d$-feasible} if there exists an $\cR_d$-connected supergraph $G$ of $H$
for which $cr_d(G)=E(H)$.
By Theorem \ref{thm:bridge}, every $d$-feasible graph is independent in $\cR_{d+1}$.
This necessary condition is not sufficient: for $t\geq 2$, let $H$ be the union of $t$ copies of $K_{d+2}$
sharing an edge $uv$ and otherwise vertex-disjoint. Then 
$H$ is $\cR_{d+1}$-independent, but the edge $uv$ cannot be connectivity-critical in a supergraph of $H$.
Finding a complete characterization of $d$-feasible graphs is an interesting
open problem.
We note that it is not known whether there exists a $d$-feasible graph for $d\geq 3$ which contains $K_{d+2}$ as a proper subgraph, see \cite[Section 6]{GJJ}.


Here we show that every $\cR_d$-independent graph is $d$-feasible for $d\geq 2$. Our proof relies on the following theorem, which may be of independent interest. We say that $G=(V,E)$ is {\em $\cR_d$-unicyclic} if $|V|\geq d+2$ and $G-e$ is minimally
$d$-rigid for some $e\in E$. An $\cR_d$-unicyclic graph contains a unique $\cR_d$-circuit $C$ as a subgraph, and
every edge in $E-E(C)$ is an $\cR_d$-bridge. Moreover, for an edge $f\in E$ we have $f\in E(C)$ if and only if $G-f$
is minimally $d$-rigid.
We shall rely on the fact that the $d$-dimensional 0- and 1-extension operations preserve $d$-rigidity.

\begin{theorem}
\label{thm:embed}
Let $H=(W,F)$ be an $\mathcal R_d$-independent graph for some $d\geq 2$.
Then
$H$ is a subgraph of some {$d$-rigid} $\mathcal R_d$-circuit $G$ on a vertex set $V\supseteq W$.
\end{theorem}

\begin{proof}
By adding edges and vertices, if necessary,
we may assume that $H$ is minimally $d$-rigid and $|W|\geq d+2$.
Thus $H$ contains a non-adjacent vertex pair $u,v$. 
Then $H'=H+uv$ is $\cR_d$-unicyclic.
Let $G=(V,E)$ be an $\cR_d$-unicyclic supergraph of $H$
which can be obtained from $H'$ by a sequence of 1-extensions, such that
each $\cR_d$-bridge of $G$ is in $F$, and the number of $\cR_d$-bridges of $G$
is as small as possible. Note that each $\cR_d$-bridge of $H'$ is in $F$, so $G$ exists.
If $G$ has no $\cR_d$-bridges, then $G$ is a $d$-rigid $\cR_d$-circuit and we are done. In what follows 
let us assume that some edge $f\in F$ is an $\cR_d$-bridge in $G$. We shall apply a suitable 1-extension operation to $G$ to obtain an $\cR_d$-unicyclic graph $G'$ in which the number of $\cR_d$-bridges in $F$ is strictly smaller.

First suppose that $d\geq 3$. Let $C$ be the unique $\cR_d$-circuit of $G$ and
let $t\in E(C)-F$. Choose a set $S\subseteq V$ of $d+1$ vertices so that $S$ contains the end-vertices of both $t$ and $f$, and let $G'$
be obtained from $G$ by a 1-extension on edge $t$, in which the new vertex $z$ is connected to the vertices of $S$.
Then $G'$ is $\cR_d$-unicyclic and its unique $\cR_d$-circuit $C'$ contains all edges incident with $z$
as well as all edges in $E(C)-t$. To see this note that for every edge $zx$ the graph $G'-zx$ is obtained from the
minimally $d$-rigid graph $G-t$ by a 0-extension, and for an edge $h\in E(C)-t$ the graph $G'-h$ is a 1-extension of the minimally $d$-rigid graph $G-h$.
Furthermore, we have $f\in E(C')$.
This follows by noting that $G'-f$ is a 1-extension of the minimally $d$-rigid graph $G-t$ on edge $f$.
Now the fact that no edge in $(F\cap E(C))\cup \{f\}$ is an $\cR_d$-bridge in $G'$ contradicts the choice of $G$.

Next suppose $d=2$. The same argument applies, unless $t=ab$ and $f=xy$ are disjoint, in which case no three-element set contains all four end-vertices. Then we 
perform two 1-extensions: first we remove $ab$ and add a new vertex $z$ adjacent to $a,b,x$,
and then, if $f$ is still an $\cR_2$-bridge, we remove $zx$, and add a new vertex adjacent to $z,x,y$.
As above, these operations make $f$
belong to the unique $\cR_2$-circuit of the resulting graph.
\end{proof}

The graph $H$ obtained from
$K_{d,|W|-d}$ by adding a complete graph $K_d$ on the 
color class of size $d$ shows, 
for $|W|\geq d+3$,
that it may be necessary to add new vertices to $H$ to find the
required $\cR_d$-circuit $G$. 
The proof shows that the number of new vertices can be bounded by a linear function of $|W|$, for each fixed $d$.

The theorem does not cover the case $d=1$, which is exceptional and easy. An $\cR_1$-independent graph $H$ (a forest) can be
embedded into an $\cR_1$-circuit (a cycle) 
if and only if $H$ has maximum degree at most two.

We can now show that every $\cR_d$-independent graph is $d$-feasible, for $d\geq 2$.

\begin{theorem}
\label{thm:embed2}
Let $d\geq 2$ and let $H=(W,F)$ be an $\mathcal R_d$-independent graph.
Then $H$ is a subgraph of an $\cR_d$-connected graph $G$ such that $cr_d(G)=F$.
\end{theorem}

\begin{proof}
By Theorem \ref{thm:embed} there exists an $\cR_d$-circuit $G$ that contains $H$
as a subgraph. 
Hence $F\subseteq cr_d(G)$. Let $J=E(G)-F$ and let $G'$ be obtained from $G$ by
attaching a copy of $K_{d+3}$ 
whose vertex set intersects $V(G)$ in $\{u,v\}$, along each edge $uv\in J$.
Since $K_{d+3}$ is $\cR_d$-connected, $G'$ is also $\cR_d$-connected.
We claim that $cr_d(G')=F$. 
First note that every edge $h$ in an attached copy
$K=K_{d+3}$, including $h\in J$, is in the closure of the
${\cal R}_d$-connected subgraph $K-h$.
%
%
%
It remains to
consider the edges in $F$.  Let $f\in F$. Then $G'-f$ is obtained 
from the $\cR_d$-disconnected graph $G-f$ by attaching copies of $K_{d+3}$.
Since the two vertices of each attachment form
an adjacent separating pair in $G'-f$, 
and the separation of an ${\cal R}_d$-circuit along a separating pair produces 
$\cR_d$-circuits (see, e.g., \cite[Lemma 2.3]{GJJ}),
it follows that
these attachments cannot merge $\cR_d$-components. Thus
$G'-f$ is also $\cR_d$-disconnected.
This proves the claim and completes
the proof of the theorem.
\end{proof}

\section*{Acknowledgements}

I thank D\'aniel Garamv\"olgyi and Soma Vill\'anyi for several useful comments.
This work was supported by the National Research, Development and Innovation Office
of Hungary, grant no. Advanced 152786, and the
MTA-ELTE Momentum Matroid Optimization Research Group.


ChatGPT-6 Astra suggested Lemma \ref{lem:local}, the extensions in Section \ref{sec:ext},
and the proof idea of Theorem \ref{thm:embed}. The
author substantially revised and improved most of the proofs, made several further changes, and wrote the current version.

\end{document}